\documentclass[11pt,oneside]{article}
\usepackage{authblk}
\usepackage{amsthm, amsmath, amssymb, bbm}
\usepackage{graphicx, wrapfig, caption, subcaption}
\graphicspath{ {./img/} }
\allowdisplaybreaks

\usepackage[dvipsnames]{xcolor}

\def\E{\mathbb{E}}
\def\R{\mathbb{R}}
\def\N{\mathbb{N}}
\def\Q{\mathbb{Q}}
\def\Z{\mathbb{Z}}
\def\P{\mathbb{P}}

\newcommand*\dd{\mathop{}\!\mathrm{d}}
\allowdisplaybreaks

\newtheorem{theorem}{Theorem}[section]

\newtheorem{proposition}{Proposition}[section]
\newtheorem{remark}{Remark}[section]
\newtheorem{lemma}{Lemma}[section]
	
\title{Stability in stochastic hypergraph matching IV: \texttt{NCOND} and general-weight case revisited}
\author{Doan Dai Nguyen, Ana Bu\v{s}i\'{c}}
\affil{Inria and DI ENS, École Normale Supérieure\\PSL University, Paris, France}
\date{December 25, 2026}

\begin{document}
	\maketitle
	\begin{abstract}
		In stochastic matching on graphs, one of the first stability criteria proven, often called \texttt{NCOND}, has proven to be crucial in the studies of average-cost optimality. In a separated work \cite{Nguyen2026c}, it was used to construct an asymptotically optimal policy with respect to average cost in some appropriate heavy traffic regime. The proof relies heavily on the notion of bottleneck, which is intrinsic to \texttt{NCOND} and is found in no other stabiliy criteria.
		
		It is expected to find an analogous condition if one wishes to extend the works on average-cost optimality to the hypergraph case. However, whilst the question of finding stability criteria in stochastic matchings on hypergaphs has been recently addressed, no analogue of \texttt{NCOND} for hypergraphs has been found.
		
		In this article, we introduce a generalisation of \texttt{NCOND}, which we show to be necessary and sufficient for stability. As a corollary, we show the linear algebraic criterion, which says that stability is equivalent to the surjectivity of the incidence matrix and the existence of a positive solution to the conservation equation, also holds for the general-weight case; this extends our earlier work on weighted matching \cite{Nguyen2026a}.
		
		Finally, this provides a suitable notion of bottleneck for stochastic hypergraph matching models, opening the possibility of studying average-cost optimality, which is treated in a separated work \cite{Nguyen2026d}.
	\end{abstract}
	
	\section{Introduction}
\label{section: introduction}

This article is the fourth in a series on necessary and sufficient criteria for the problem of stochastic matching on hypergraphs. Such a model is characterised by a hypergraph $G = (V, E)$ and a distribution $\mu$ on $\R_{\geq 0}^V$, where at time $t$, a batch $k = (k_v)_{v \in V}$, with $k_v$ class-$v$ items, is drawn i.i.d. according to $\mu$, which then arrives in the buffer, waiting to be matched according to the hyperedges. It is possible that there are multiple feasible matchings, and in all cases, we are not obliged to realise any of them; all these choices must be made by specifying a matching policy. In this context, stability means that the prescribed matching policy may guarantee reducing the buffer size to a uniformly bounded size in finite expected time.

This series has studied the question of finding necessary and sufficient criteria for stability in the classical setting \cite{Nguyen2026} where the matching hypergraph $G$ is unweighted and only one item of some given class arrives at a time - meaning $\mu$ can be seen as a distribution on $V$, as well as a more general setting where arbitrary weights are allowed \cite{Nguyen2026a}. In particular, the possibility of having negative weights allow modelling more general applications, such as assembly-to-order systems and production lines.

The central idea acting as the connecting thread throughout this series has been the framework of online assignment, whereby the matching type for every item is fixed upon arrival, and by choosing appropriate matching types, we may reduce the imbalance of items within each matching type, rendering the system stable. This idea proves to easily adapt to the more general setting, not only the case above but also with reneging \cite{Nguyen2026b}.

\subsection{The graph case and \texttt{NCOND}}

However, in case of stochastic matching on graphs, this was not how the question of stability studied in the first place. Generalising a similiar condition of stability for the bipartite graph case \cite{Busic2013}, Mairesse and Moyal derived the so-called \texttt{NCOND} criterion characterising stability in the general graph case \cite{Mairesse2016}; this was done before the introduction of the online assignment framework, and thus the notion of online assignment does not appear in this condition.

If $G = (V, E)$ is a graph, the condition reads for all independent sets $U$, we have $\delta_U = \mu(N(U)) - \mu(U) > 0$, where $N(U)$ is the neighborhood of $U$. Whilst deferring a more detailed discussion to later sections, in its essence, this says that if we always realise all the matching possibles, then by considering the newly arriving item, it is more likely that the current buffer decreases than increases, hence the system is stable.

\subsection{The need for \texttt{NCOND}}

On the one hand, this condition has proven to play a central role in the theory of stochastic matching. As we mentioned above, an analogous condition exists for the bipartite graph case \cite{Busic2013}, and by identifying the sets $U$ minimising $\delta_U$, Bu\v{s}i\'{c} and Meyn constructed an asymptotically optimal policy with respect to the average cost criterion in some appropriate heavy-traffic regime \cite{Busic2015}. This approach is indeed applicable to the general graph case \cite{Nguyen2026c}, and one may suspect it to be the case for the hypergraph case as well.

This line of works proves to be vital, as it gives matching policies with optimal average cost under a linear cost function. A special instance arises when this cost function is simply the buffer's size; these policies have asymptotically optimal average queue length with bounded regret, which, per Little's law, translates to optimal average waiting time.

To give an example, consider the problem of living-donor transplant problem, where patients in need of an organ may arrive with a donor willing to give the said organ, who can be a friend, a colleague, or a family member. However, due to biological constraints such as antibodies or blood types, the organ donation might not be feasible, but this can be remedied by matching them with another patient-donor pair, where the patient in one can receive the organ of the other's donor. We can model this as a stochastic matching problem on graph $G = (V, E)$ where the vertices are the categories of patient-donor pairs, and the edges denote the possible exchanges. In this case, decreasing waiting time is correlated with a reduction in risk of death and an increase in the odds of succesful recovery \cite{Helantera2014}.

On the other hand, in case of living-donor organ transplant, Roth, S\"{o}nnez, and \"{U}nver showed that by incorporating multi-party exchange, we can reduce the waiting time even further, and this improvement is intrinsic, meaning it cannot be achieved by any matching policies within the bilateral exchanges alone; this is what motivates the study of stochastic matching on hypergraphs in the first place \cite{Nguyen2026}.

The question of finding average-cost optimal matching policies on \emph{hypergraphs}, however, at the moment of writing, is still open; in the context of the example given above, the necessity of such policies is beyond any doubt. That being said, there are not many known approches for the construction of such policies; the arrivals' stochasticity and the matching constraints prevent us from using effectively tools from queueing theory and combinatorial optimisation.

It seems that the most promising direction is to extend the approach by Bu\v{s}i\'{c} and Meyn, but this is done using the framework of workload relaxation by Meyn \cite{Meyn2007}, which crucially relies on the notion of bottleneck. In case of bipartite graphs \cite{Busic2015} as well as general graphs \cite{Nguyen2026c}, this is given by the set $U$ minimising $\delta_U$ which in turns comes from \texttt{NCOND}, and if one dares hope to do the same for hypergraphs, an analogous condition \texttt{HYP-NCOND} is required.

\subsection{Literature review}

Amongst the few works in this direction has been that of Rahme and Moyal \cite{Rahme2021}, where many generalisations of \texttt{NCOND} were considered, but none proven to be both necessary and sufficient. The difficulty lies in the fact that in the graph case, hiding under \texttt{NCOND} is the assumption that we realise all feasible matchings at all time, which gives a greedy policy, but such policy does not always stabilise in the hypergraph case \cite{Kerimov2024}.

Strictly speaking, \texttt{NCOND} is applicable to the \emph{unweighted} graph case, and in this classical setting, we have shown that our stability criteria are directly equivalent to \texttt{NCOND} \cite[Section 6]{Nguyen2026}, but the proof remains technical.

\subsection{Contribution and organisations}

In this article, we propose an analogue of \texttt{NCOND} for the hypergraph case, not only for the unweighted, but also the \emph{general}-weight hypergraphs. As a corollary, we extend the linear algebraic criterion \cite[Condition (3)]{Nguyen2026a} to the general-weight case; a similar condition was derived earlier in the same paper \cite[Theorem 7.1]{Nguyen2026a}, but this requires introducing some matrix $N \in \N^{E \times E}$ whose value and existene are not clear to be computable in polynomial time.

Under individual arrival setting, such a condition \texttt{HYP-NCOND} was first proposed by Verm\`{e}s in his Master thesis \cite{Vermes2021} and proven to be necessary and sufficient for Markovian policies. We extend the proof of necessity to all non-preemptive policies. In contrast to Verm\`{e}s' deterministic-review policy, we construct a stabilising policy with randomised review with optimal average queue length up to a multiplicative constant.

As mentioned, the quest for \texttt{NCOND} stems from the construction of average-cost optimal policies. Using the analogous \texttt{NCOND}, we have indeed successfully constructed such a policy, which we leave to be the subject of a separated article.

This article, however, is organised as follow:
\begin{itemize}
	\item In Section \ref{section: necessity}, we reinterpret \texttt{NCOND} in the graph case as a family of linear programming problems; this was partially done when we constructed average-cost optimal policies \cite[Section 5]{Nguyen2026c}. The advantage of this viewpoint is that it is directly generalisable to the hypergraph case, which gives us the sought-after analogue of \texttt{NCOND}, as well as a proof of its necessity.
	
	\item In Section \ref{section: graph case}, we discuss how to recover the graph-case \texttt{NCOND} from this analogue, as well as how this new generalisation hints at the fact that greedy policies are not maximally stable.
	
	\item In Section \ref{section: sufficiency}, using hypergraph \texttt{NCOND}, we construct a maximally stable policy. To our best knowledge, this is the first policy whose stability is shown \emph{not} via Foster-Lyapunov theorem; we present a separated technique to bound its performance.
	
	\item Recall the linear algebraic criterion says that $(G, \mu)$ is stabilisbale if and only if $G$ is surjective and the conservation equation $G\lambda = \mu$ admits a positive solution $\lambda \in \R_{> 0}^E$. Comte et al. showed this for graphs \cite{Comte2021}; we later showed this for hypergraphs \cite{Nguyen2026}, and eventually for the non-negative-weight case \cite{Nguyen2026a}.
	
	Using our new stability criterion, in Section \ref{section: sufficiency}, we show that it in fact holds for the \emph{general}-weight case.
\end{itemize}

Aside from the aforementioned, Section \ref{section: preliminaries} introduces notations and our setting, and Section \ref{section: conclusion} concludes with some final remarks.
	\section{Preliminaries}
\label{section: preliminaries}

\subsection{Matching models}

The setting is similar to other articles in the series \cite{Nguyen2026a}. In particular, we are given a hypergraph $G = (V, E)$ on a finite set of vertices $V$ denoting the item classes, and edges $E$ denoting the matching types. By abuse of notation, we write $(u, e) \in G$ to mean $u \in e$ and $e \in G$; when this is the case, we assign a non-zero weight $G_{u, e} = e_u$, otherwise we set $G_{u, e} = e_u = 0$.

We also have a distribution $\mu$ on $\R_{\geq 0}^V$. We assume that $\mu$ has finite first and second moment, and denote
\[
	\mu_v = \int_{R_{\geq 0}^V} k_v \dd \mu(k),
\]
as well as
\[
	\|\mu\|_1 = \sum_{v \in V} \mu_v = \int_{R_{\geq 0}^V} \|k\|_1 \dd \mu(k).
\]

These two objects together define a matching model $(G, \mu)$. We quantify the state of the buffer by a stochastic process $Z = (Z_v(t))_{v \in V, t \in \N}$, where $Z_v(t)$ denotes the number of class-$v$ items at time $t$ in the buffer. A realisation is as follow: we start with some initial buffer $Z(0)$. Then, at time $t$, a batch $k = k(t)$ is drawn i.i.d. according to $\mu$, and $k_v$ class-$v$ items arrive in the buffer.

Let $B_v(t)$ be the number of class-$v$ items after the arrivals but before any matchings, we have
\[
	B(t) = Z(t) + k(t).
\]
Using these items, we may form matching. A type-$e$ matching is formed by a collection of items, with $e_v$ class-$v$ items for each $v \in V$. A collection of matchings $m$ can be seen as a vector $(m_e)_{e \in E} \in \N^E$, where $m_e$ denotes the number of type-$e$ matchings.

Such collection is feasible if the current buffer state allows it, meaning for all $v \in V$, we have $B_v(t) \geq m_v = \sum_{e \in E} m_e e_v$. If that is the case, and that we choose to realise $m = m(t)$, then the matched items leave the queue, and the resulting buffer is 
\[
	Z(t+1) = B(t) - m(t) = Z(t) + k(t) - m(t).
\]

\subsection{Matching policies}

It is possible that at time $t$, there are more than one feasible collection of matchings $m$ (note that $m = 0$ is always feasible), and even if there is only one non-zero, we are \emph{not} obliged to realise it. As such, we have to decide which matching collection $m(t)$ to realise at time $t$, by specifying a matching policy.

A matching policy can be seen as a collection of functions $\Phi = (\Phi_t)_{t \in \N}$ where $\Phi_t$ returns $m(t)$. Naturally, we require $\Phi$ to be non-anticipative, meaning that it is measurable with respect to the natural filtration $\mathcal{H} = (\mathcal{H}_t)_{t \in \N}$ generated by the arrivals $k = (k_v(t))_{v \in V, t \in \N}$ and some independent sources of randomness $U = (U(t))$ where $U(t)$ is an independent random variable.

As usual, we say that $\Phi$ is Markovian if $\Phi_t$ depends only on $U(t)$, $k(t)$, $Z(t-1)$ and $t$, and if $\Phi$ is Markovian but $\Phi_t$ does not depend on $t$, we then say that $\Phi$ is stationary.

In all cases, one of the first desired properties of a matching \emph{system} $(G, \mu, \Phi)$ - in contrast with a matching \emph{model} where the matching policy $\Phi$ is still to be specified - is stability. In the context of living-donor organ transplant, this roughly says that all patients, regardless of the state of the queue and the moment at which they arrive, are expected to get matched and leave the queue in finite expected time, although that time may depend on the queue at the moment of arrival. Formally speaking, we require that there exists some compact set $C \subset \R_{\geq 0}^V$ such that for all $T \in \N$, we have
\[
	\E[\min\{t \geq 0 \mid Z(T + t) \in C\} \mid \mathcal{H}_T] < \infty.
\]
As a special case, if $\Phi$ is Markovian, $Z$ is a Markov chain, and the stability of $(G, \mu, \Phi)$ is equivalent to the positive recurrence of $Z$.
	\section{Analogue of \texttt{NCOND} and necessity}
\label{section: necessity}

To generalise \texttt{NCOND}, it is worth revisiting its origin and the intuition behind this condition.

\subsection{Revisiting the graph case}

In the case $G$ is a graph, \texttt{NCOND} says that $(G, \mu)$ is stabilisable if and only if for all independent sets $U$, we have $\mu(N(U)) > \mu(U)$ \cite[Proposition 2]{Mairesse2016}. The idea behind is that suppose at time $t$, we consider the buffer's content after the arrivals but before the matchings $B(t)$. If we match greedily, then at time $t$, the bufffer's content before the arrivals $Z(t)$ has no feasible matchings, meaning its support $U = \{v \mid Z_v(t) > 0\}$ is an independent set.

At time $t$, since we match greedily, each arriving item of class in $U$ increases the buffer, and each that in $N(U)$ decreases the buffer; if the arriving item is of class outside $U \cup N(U)$, we yield a new independent set. Ignoring this last case, the buffer size restricted to $U \cup N(U)$ changes by $\mu(U) - \mu(N(U))$ in expectation, and what \texttt{NCOND} says is that this amount is always negative.

The proof of necessity is by considering what happens when this is no longer the case. In particular, if there exists some independent set $U$ such that $\mu(U) \geq \mu(N(U))$, then consider the process
\[
	Y(t) = \sum_{u \in U} Z_u(t) - \sum_{v \in N(U)} Z_v(t).
\]

We have that $Y$ is a one-dimensional lower bound of $Z$, in the sense where we immediately have by triangle inequality,
\[
	|Y(t)| \leq \sum_{u \in U} Z_u(t) + \sum_{v \in N(U)} Z_v(t) \leq \|Z(t)\|,
\]
so if $(G, \mu)$ is stabilisable, then at any time $T$, we have
\[
	\E\left[\min\left\{t \Bigg| |Y(T + t)| \leq \max_{z \in C} \|z\|_1\right\} \Bigg| \mathcal{H}_T\right] \leq \infty,
\]
but at the same time, $\mu(U) \geq \mu(N(U))$ implies that $Y$ is a submartingale. Doob's martingale inequality then implies that $Y(t)$ is bounded by $\max_{z \in C} \|z\|_1$ for all $t$ almost surely.

However, this also includes $Y(0)$, which may take arbitrary large values, a contradiction.

This seems to be a simply more complicated rewriting of the usual argument by the law of large numbers as used by Mairesse and Moyal \cite[Proposition 2]{Mairesse2016}. Nevertheless, the construction of $Y$ is directly liked with that of workload relaxation we have used to construct an average-cost optimal policy, and in particular, the workload process we constructed is simply $Y$ for an appropriately chosen independent set $U^*$ \cite{Nguyen2026c}. As such, we may hope that a generalisation of $Y$ will bring forth that of the workload process and of \texttt{NCOND}.

Back to the question of stability, the crucial observation is that this proof of necessity relies on vectors $\omega \in \R^V$ such that
\begin{enumerate}
	\item $\|\omega\|_\infty = 1$,
	\item $\langle \omega, \mu \rangle \geq 0$,
	\item and for all $e = (u, v) \in E$, we have $\omega_u + \omega_v \leq 0$.
\end{enumerate}
Then by defining $Y = \langle \omega, Z \rangle$, by H\"{o}lder's inequality, the first condition implies that $|Y(t)| \leq \|Z(t)\|_1$, and the second condition implies that \emph{if we ignore the matching}, we have 
\[
	\E[\Delta Y] = \E[Y(t+1) - Y(t)] = \E[\langle \omega, Z(t+1) - Z(t)\rangle] = \langle \omega, \mu\ \rangle \geq 0,
\]
meaning that if we ignore the matchings, then $Y$ is a submartingale.

Of course, matchings may make $Y$ decrease, which is the point of the third condition: if we have a type-$e$ matching, then $Y$ will \emph{decrease} by $\omega_u + \omega_v$, and the third condition says that by realising matchings, the value of $Y$ will at least not decrease, so in all cases, $Y$ is a submartingale.

In rough terms, such a vector $\omega$ exhibits a reasonable way that $(G, \mu)$ may not be stable, and \texttt{NCOND} essentially say that if there is no way for $(G, \mu)$ to be reasonably unstable, meaning that there is no such $\omega$, then it must be stable.

\subsection{The hypergraph case}

At the cost of a more technical appearance, the advantage of this formulation of \texttt{NCOND} is that it directly generalises to the hypergraph case.

Amongst the three conditions for $\omega$, we may ignore the first one, for it may be simply obtained by renormalisation. Consider the set of all vectors $\omega$ satisfying the third condition, which we denote by
\[
	\mathcal{C} = \left\{\omega \Biggm| \forall e \in E, \sum_{u \in e} e_u \omega_u \leq 0\right\}.
\]
Our new \texttt{NCOND} says that all $\omega \in \mathcal{C}$ must fail the second condition.

\begin{equation}
	\label{eq: ncond}
	\tag{\texttt{HYP-NCOND}}
	\textrm{\parbox{.5\textwidth}{For all $\omega \in \mathcal{C} \setminus \{0\}$, we have $\langle \omega, \mu \rangle < 0$.
	}}
\end{equation}

The proof of necessity goes as we have outlined above.

\begin{lemma}
	\label{lemma: necessity}
	Condition \eqref{eq: ncond} is necessary for stability.
\end{lemma}
\begin{proof}
	We argue by contrapositive. Suppose there exists $\omega \in \mathcal{C}$ such that $\langle \omega, \mu \rangle \geq 0$. Let $Y(t) = \langle \omega, Z(t)\rangle$. If no matchings are ever realised, then we have 
	\[
		\E[\Delta Y] = \E[Y(t+1) - Y(t)] = \E[\langle \omega, Z(t+1) - Z(t)\rangle] = \langle \omega, \mu \rangle \geq 0,
	\]
	and any type-$e$ matching will increase $Y$ by $-\sum_{u \in e} e_u \omega_u \geq 0$, so $Y$ is a submartingale.
	
	On the other hand, by H\"{o}lder's inequality, we have
	\[
		|Y(t)|\leq \|\omega\|_\infty \|Z(t)\|_1,
	\]
	so if $(G, \mu)$ is stabilised, for some compact set $C$, we have
	\[
		\E\left[\min\left\{t \Biggm| |Y(T + t)| \leq \max_{z \in C} \|z\|_1\right\} \Biggm| \mathcal{H}_T\right] \leq \infty,
	\]
	and by Doob's submartingale inequality, we have that $Y(t)$ is bounded by $\max_{z \in C} \|z\|_1$ for all $t \geq 0$ almost surely.
	
	However, this also includes $Y(0)$, which may take arbitrarily large values since $\omega \neq 0$, a contradiction. Thus $(G, \mu)$ is not stabilisable.
\end{proof}
	\section{Graph case}
\label{section: graph case}

\subsection{\texttt{NCOND} as a special case of \ref{eq: ncond}}

The previous section has shown how to see \ref{eq: ncond} as a generalisation of \texttt{NCOND} where we have simply extended the argument in a more formal linear algebraic fashion, instead of interpreting it combinatorically as in the graph case. But how to recover \texttt{NCOND} from \ref{eq: ncond}?

Assume again that $G$ is a graph, and consider the cone $\mathcal{C}$ in this case. Let $\{\omega^i \mid i \in I\}$ be the set of vectors corresponding to the extreme rays of $\mathcal{C}$, so that we may write $\mathcal{C} = \bigoplus_{i \in I} \R_{\geq 0} \omega^i$; by possibly an appropriate renormalisation, we may assume that $\|\omega^i\|_\infty = 1$.

For $\omega \in \mathcal{C}$, we may write $\omega = \sum_{i \in I} w_i \omega^i$ for some $w_i \geq 0$, so in particular, we have that if for all $i \in I$, we have $\langle \omega^i, \mu \rangle < 0$, then \ref{eq: ncond} is satisfied. The converse is immediate, so in fact this is an equivalent reformulation of \ref{eq: ncond}.

Now let us fix $i \in I$ and see the value of $\omega^i$. Such a vector satisfies
\begin{itemize}
	\item $|\omega^i_u| \leq 1$ for all $u \in V$,
	\item $|\omega^i_u| = 1$ for some $v \in V$,
	\item $\omega_u + \omega_v \leq 0$ for all $(u, v) \in E$.
\end{itemize}
On top of that, as $\omega^i$ is an extreme ray of $\mathcal{C}$, there exists a form $\ell^i : \cdot \mapsto \left\langle \frac{\cdot}{\|\cdot\|_\infty}, c \right\rangle$ for some $c \in \R^V$ such that its maximum over $\mathcal{C}\setminus \{0\}$ is attained \emph{only} at (positive scalar multiple) of $\omega^i$. This means that $\omega^i$ is the unique solution to the problem
\begin{equation}
	\label{eq: linear programming}
	\begin{aligned}
		& \text{maximise} & \sum_{u \in V} c_u x_u & \\
		& \text{subject to} \quad& x_u + x_v& \leq 0, \quad & \{u, v\} \in E\\
		& & x_u & \in [-1,1] \quad & u \in V \\
		& & \|x\|_\infty = 1
	\end{aligned}
\end{equation}

Readers familiar with our work on average-cost optimal policies may recognise this as the family of linear programming problems to find the bottleneck, up to some sign convention \cite[Section 6]{Nguyen2026c}. In particular, we have shown that this problem admits an integer solution.

\begin{lemma}[{\cite[Lemma 5.1]{Nguyen2026c}}]
	\label{lemma: rounding}
	\eqref{eq: linear programming} admits integer optimal solution.
\end{lemma}
\begin{proof}
	Let $x^*$ be an optimal solution of $\eqref{eq: linear programming}$ and $x$ be the rounding of $x^*$, defined by
	\[
	x_u = \begin{cases}
		-1 & \text{ if } x_u < 0 \\
		0 & \text{ if } x_u = 0 \\
		1 & \text{ if } x_u > 0
	\end{cases}.
	\]
	This is a feasible solution, as the only way for $x_u + x_v > 0$ is that $(x_u, x_v) \in \{(1, 0), (0, 1), (1, 1)\}$, implying that $x_u^* + x_v^* > 0$. As $\|x^*\|_\infty = 1$, we have that $x^*$ has a non-zero coordinate, and thus so does $x$. We claim that $x^*$ is also optimal, meaning that $\sum_{u \in V} c_u x_u \geq \sum_{u \in V} c_u x_u^*$. 
	
	Indeed, suppose the contrary, that $\sum_{u \in V} c_u x_u < \sum_{u \in V} c_u x_u^*$. Let $y = (y_u)_{u \in V}$ be given by $y_u = x_u^* - x_u$, we have $\sum_{u \in V} c_u y_u > 0$. Consider $x'_u = x_u^* - \varepsilon y_u$ for some $\varepsilon > 0$ to be fixed later, we have that for all edges $(u, v) \in E$, 
	\[
		x'_u + x'_v = x_u^* + x_v^* + \varepsilon\left(y_u + y_v\right).
	\]
	If $x_u^* + x_v^* = 0$, then $x_u + x_v = 0$ and $y_u + y_v = 0$, thus $x'_u + x'_v = 0$. Otherwise, we have $|y_u + y_v| \leq 4$, so it suffices to choose $0 < \varepsilon < -\frac{1}{4} \min_{x_u^* + x_v^* < 0} x_u^* + x_v^*$, so that $x'_u + x'_v \leq 0$.
	
	We yield a feasible solution, for if $|x_u^*| = 1$ for some $u$, then $x_u = x_u^*$, and so $x'_u = x_u^*$, implying $\|x'\|_\infty = 1$. However, this implies that 
	\[
		\sum_{u \in V} c_u x'_u = \sum_{u \in V} c_u x_u^* + \varepsilon \sum_{u \in V} c_u y_u > \sum_{u \in V} c_u x_u^*,
	\]
	contradicting the fact that $x^*$ is an optimal solution.
\end{proof}

In fact, by the uniqueness of the solution $\omega^i$ of \eqref{eq: linear programming} and the Lemma above, we must have that $\omega^i \in \{-1, 0, 1\}^V$.

Let $U = \{u \mid \omega_u^i = 1\}$, the fact that for all $(u, v) \in E$, we have that $\omega_u^i + \omega_v^i \leq 0$ implies that for every edge $(u, v)$, if $u \in U$, then $v \not\in U$, implying that $U$ is an independent set, and if $v \in N(U)$, then $\omega_v^i = -1$; conversely, if $\omega_v^i = -1$, then $v$ must be in $N(U)$, for otherwise we could have $\omega_v^i = 0$ without violating any constraints but end up with a small value $\ell(\omega^i)$. This implies that
\[
	N(U) = \{v \mid \omega_v^i = -1\}.
\]
Then $\sum_{u \in V} c_u \omega_u^i = c(U) - c(N(U))$, and \texttt{NCOND} implies \ref{eq: ncond}.

Conversely, any independent set $U$ defines such a vector $\omega$ simply by defining
\[
	\omega_u = \begin{cases}
		1 & \text{ if } u \in U \\
		-1 & \text{ if } u \in N(U) \\
		0 & \text{ otherwise}
	\end{cases},
\]
and $\mu(U) - \mu(N(U)) = \langle \omega, \mu \rangle$, so \ref{eq: ncond} implies \texttt{NCOND}. As such, these two conditions are equivalent.

\begin{proposition}
	If $G$ is a graph, then \texttt{NCOND} and \ref{eq: ncond} are equivalent.
\end{proposition}

\subsection{Why might greedy policies fail to be maximally stable?}

In summary, we have constructed a mapping from the extreme rays of $\mathcal{C}$ to the independent sets of $G$ (though it is \emph{not} a bijection; such a mapping is in fact a bijection from the extreme rays of $\mathcal{C}$ to the \emph{maximal} independent sets of $G$).

This gives a combinatorial interpretation of the extreme rays of $\mathcal{C}$, and thus of \ref{eq: ncond}, and it is precisely this viewpoint that is lost when we move to hypergraphs. The analogous formulation of \eqref{eq: linear programming} for the case $G$ being hypergraphs may admit non-integer solutions, and indeed, one can easily construct examples where $\omega^i$'s admit non-integer (though always rational) coordinates. The proof of Lemma \ref{lemma: rounding} uses heavily the fact that $G$ is a graph.

A greedy policy acts by reducing an arbitrary buffer state to another state whose support is an independent set; an analogue of that for stochastic matching on hypergraphs would require reducing it to a state whose support corresponds to an extreme ray, but since such a ray may have non-integer coordinates, it is not clear what this means.
	\section{Stabilising policy and sufficiency}
\label{section: sufficiency}

\subsection{Linear algebraic criterion}

In the case of non-negative weights, meaning when $e_u \geq 0$ for all $(u, e)$, we have a linear algebraic criterion for stability, that $(G, \mu)$ is stabilisable if and only if $G$ is surjective and the conservation equation $G\lambda = \mu$ admits a positive solution $\lambda \in \R_{> 0}^E$ \cite[Theorem 5.1]{Nguyen2026a}. This result reconfirmed and extended that of the graph case \cite{Comte2021}.

However, we showed this using the online assignment framework, and a weakness of this approach is that it requires the weights to be non-negative. To study the general-weight case, we have introduced the notion of generalised matching types \cite{Nguyen2026a} which reduces the general-weight case to the non-negative-weight case, at the expense of having infinitely many matching types \cite[Section 6]{Nguyen2026a}.

The infinitness was later remedied by a topological argument \cite[Section 7]{Nguyen2026a}, but the disadvantage of this line of argument is that it no longer preserves the linear algebraic criterion above \cite[Theorem 7.1]{Nguyen2026a}. The question of whether the same linear algebraic criterion holds for the general-weight case has been left open.

In this Subsection, we answer affirmatively to this question.

\begin{theorem}
	\label{theorem: main result}
	The following statements are equivalent:
	\begin{itemize}
		\item $(G, \mu)$ is stabilisable;
		\item (\texttt{HYP-NCOND}) for all $\omega \in \mathcal{C}\setminus \{0\}$, we have $\langle \mu, \omega \rangle < 0$;
		\item $G$ is surjective and the conservation equation $G\lambda = \mu$ admits a positive solution $\lambda \in \R_{> 0}^E$.
	\end{itemize}
\end{theorem}
\begin{proof}
	The fact that \ref{eq: ncond} is satisfied is equivalent to saying that $\mu$ lies in \emph{the interior of} $\mathcal{C}^*$ (and not only in $\mathcal{C}^*$, as the inequality sign in \ref{eq: ncond} is strict).
	
	Already, this implies that the interior of $\mathcal{C}^*$ is non-empty, meaning that its extreme rays, which are precisely $(e_v)_{v \in V}$ for $e \in E$, form a spanning family of $\R^V$, implying that $G$ is surjective. Morever, since $\mathcal{C}^* = \bigoplus_{e \in E} \R_{\geq} e$, there exists $\lambda = (\lambda_e)_{e \in E} \in \R_{> 0}^E$ such that $\mu = \sum_{e \in E} \lambda_e e = G \lambda$, so the conservation equation indeed admits a positive solution.
	
	However, this only showst that \ref{eq: ncond} implies the linear algebraic criterion. Next, we show that the linear algebraic criterion implies the more general, elaborated one \cite[Theorem 7.1]{Nguyen2026a}, which in turns implies stability. As \ref{eq: ncond} is necessary per Lemma \ref{lemma: necessity}, this completes the proof.
	
	It thus remains to show the existence of a matrix $N \in \N^{E\times E}$ such that $G_N = G\cdot N$ is surjective and the equation $G_N \lambda = \mu$ admits a positive solution $\lambda \in \R_{> 0}^E$.
	
	To this end, consider the lattice $\mathcal{L} = \bigoplus_{e \in E} \Q_{\geq 0} \cdot e$, which is dense in $\mathcal{C}^*$. As $\mu$ is in the interior of $\mathcal{C}^*$, one may find some vectors $\eta_1, \eta_2, \ldots$ in $\mathcal{L}$, such that $\mu$ lies in the interior of the cone $\mathcal{C}'$ spanned by these vectors; by Carathéodory's theorem applied to the projection of $\mu$ and $\eta_1, \eta_2, \ldots$ onto some hyperplane intersection $\mathcal{C}'$, it suffices to have $|E|$ such vectors.
	
	For $i = 1, 2, \ldots, |E|$, we can replace $\eta_i$ by some appropriate multiples and assume without loss of generality that $\eta_i \in \bigoplus_{e \in E} \N \cdot e$; the cone $\mathcal{C}' = \text{Cone} (\{\eta_i \mid 1 \leq i \leq |E|\})$ remains invariant.
	
	Now write $\eta_i = \sum_{j \in E} N_{i, j} e$, we obtain a matrix $N$, and the extreme rays of $\mathcal{C}'$ are the columns of $G_N$. As the former has non-empty interior, the latter is surjective. Since $\mu$ is in the interior of $\mathcal{C}'$, there exists $\lambda \in \R_{> 0}^E$ such that $\mu = \sum_{i \in E} \lambda_i \eta_i$, or equivalently $G_N \lambda = \mu$, as desired.
\end{proof}

\begin{remark}
	This proof also gives a new way to interpret the more elaborated linear algebraic criterion given for the general-weight case. In particular, it answers a problem that we have left open in the earlier paper: before, we only showed that such a matrix $N$ exists, but this proof shows \emph{how to construct it}.
	
	As a result, the $L_+$-MaxWeight and the family of online assignment policies constructed in the earlier paper \cite{Nguyen2026a} are also constructive.
\end{remark}

\subsection{A stabilising policy}

We have demonstrated how to generalise \texttt{NCOND} to \ref{eq: ncond}, but what remains unclear is how to generalise \emph{the greedy policy} that proved that \texttt{NCOND} is sufficient, in order to have the same for \ref{eq: ncond}.

Recall that in the online assignment framework where the stability criteria are motivated from a mechanism of stabilisation, from which we derive their proof of sufficiency almost immediately \cite{Nguyen2026, Nguyen2026a, Nguyen2026b}, our generalisation \ref{eq: ncond} is motivated by the philosophy that if there is no way for the model to be unstabilisable, then it must be stabilisable. However, this does not show us \emph{how} to stabilise a model.

To this end, it suffices to go one step further, and translate the stability of the model along all directions in $\mathcal{C}$ to that of the model itself.

We assume in this section that $G$ has non-negative weights, meaning $G \in \R_{\geq 0}^{V \times E}$; per the last Subection, this is not restrictive.

\begin{lemma}
	\label{lemma: sufficiency}
	\ref{eq: ncond} gives a constructive stabilising policy.
\end{lemma}
\begin{proof}
	We reuse the notation $\{\omega^i \mid i \in I\}$ for the vectors corresponding to the extreme rays of $\mathcal{C}$. For each $i \in I$, let $W_i(t) = \langle \omega^i, Z(t) \rangle$. Suppose at time $T$, we have the buffer state after the arrivals but before the matchings $B(t) = b$; without loss of generality, we may assume $T = 0$, as we will construct a stationary policy.
	
	If no matchings are made at time $t$, we have $m(t) = 0$, so 
	\[
	\begin{aligned}
		\E[\Delta W_i(t)]
		& = \E[W_i(t+1) - W_i(t)] = \langle \omega^i, \E[\Z(t+1) - Z(t)] \rangle \\
		& = \langle \omega^i, \E[k(t)] \rangle = \langle \omega^i, \mu \rangle := -\delta_i < 0.
	\end{aligned}
	\]
	The general idea is that even if no matchings are ever made, the process $W_i(t)$ is a supermatingale, so eventually we have $W_i(t) \leq 0$ for some $t$. Wait long enough, and at some time $t$, we will have $W_i(t) \leq 0$ for \emph{all} $i \in I$.
	
	When this is the case, we have that $W_i(t) = \langle \omega^i, B(t) \rangle \leq 0$ for all $i \in I$, and since $\R_{\geq 0} \omega^i$'s are the extreme rays of $\mathcal{C}$, we will have $\langle \omega, B(t) \rangle \leq 0$ for all $\omega \in C$.
	
	In particular, this implies that $B(t)$ is in the polar cone $\mathcal{C}^*$ of $\mathcal{C}$. Using the representation
	\[
		\mathcal{C} = \left\{\omega \Biggm| \forall e \in E, \sum_{u \in e} e_u \omega_u \leq 0\right\},
	\]
	we have
	\[
		\mathcal{C}^* = \{w \mid \forall \omega \in \mathcal{C}, \langle w, \omega \rangle \leq 0\} = \bigoplus_{e \in E} \R_{\geq 0} e,
	\]
	where we interpret a hyperedge $e \in E$ as a vector $(e_v)_{v \in V} \in \R^V$.
	
	This means that there exists $(\beta_e)_{e \in E} \in \R_{\geq 0}^E$ such that
	\[
		B(t) = \sum_{e \in E} \beta_e e,
	\]
	so in particular, the matching collection $m(t)$ given by $m_e(t) = \lfloor \beta_e \rfloor$ is feasible. Realising this collection, the resulting buffer's size is bounded by
	\[
		\|Z(t+1)\|_1 = \sum_{e \in E} (\beta_e - \lfloor \beta_e \rfloor) \|e\|_1 \leq \sum_{e \in E} \|e\|_1 = \|G\|_1,
	\]
	and it suffices to have the compact set $C = \{x \mid \|x\|_1 \leq \|G\|_1\}$, where we have interpreted $G$ as a matrix in $\R_{\geq 0}^{V \times E}$, so that $\|G\|_1$ denotes its $L_1$-norm.
	
	All that remains is to show that this happens in finite expected time. An easy way to do so is by denoting
	\[
		\tau = \min\{t \mid \forall i \in I, W_i(t) \leq 0\},
	\]
	and see that 
	\[
		\{\tau > n\} \subseteq \bigcup_{i \in I}  \{W_i(n) > 0\},
	\]
	so in particular, we have the union bound
	\[
		\P(\tau > n) \leq \sum_{i \in I} \P(W_i(n) > 0),
	\]
	implying
	\[
		\E[\tau] = \sum_{n = 0}^\infty \P(\tau > n) \leq \sum_{n = 0}^\infty \sum_{i \in I} \P(W_i(n) > 0) = \sum_{i \in I} \sum_{n = 0}^\infty \P(W_i(n) > 0).
	\]
	
	Now fix $i \in I$, and consider $\sum_{n = 0}^\infty \P(W_i(n) > 0)$. Define $z_i = \langle \omega^i, z\rangle$, $\xi_i(n) = \Delta W_i(n) + \delta_i$, and $T_i(n) = \sum_{t = 0}^{n-1} \xi_i(t)$, we have
	\[
		W_i(n) = z_i - n\delta_i + T_i(n).
	\]
	For $n \geq N_i = \left\lceil \frac{2\max\{z_i, 0\}}{\delta_i}\right\rceil$, the event $W_i(n) \geq 0$ implies
	\[
		T_i(n) \geq \frac{n\delta_i}{2},
	\]
	therefore
	\[
		\sum_{n = N_i}^\infty P(W_i(n) > 0) \leq \sum_{n = N_i}^\infty \P\left(|T_i(n)| \geq \frac{n\delta_i}{2}\right).
	\]
	
	The variables $\xi_i(n)$ are i.i.d. and have mean $0$. By Cauchy-Schwarz inequality,
	\[
		\E[|\Delta W_i(t)|^2] \leq \|\omega^i\|_2^2 \E[\|\Delta X(t)\|_2^2] = \|\omega^i\|_2^2 \E[\|k(t)\|_2^2] = \|\omega^i\|_2^2 \|\mu\|_2^2,
	\]
	so in particular $\xi_i(n)$ has finite variance. By Hsu–Robbins–Erd\H{o}s theorem, we have
	\[
		\sum_{n = N_i}^\infty \P\left(|T_i(n)| \geq \frac{n\delta_i}{2}\right) < \infty,
	\]
	as desired.
\end{proof}

\begin{remark}
	It should be noted that the condition $G$ being non-negative weighted is crucial. When we have $Z(t) = \sum_{e \in E} \beta_e e$ with $\beta \in \R_{\geq 0}^E$, we have allowed $m_e(t) = \lfloor \beta_e \rfloor$, which is feasible because for all $v \in V$,
	\[
		\sum_{e \in E} m_e(t) e_v \leq \sum_{e \in E} \beta_e e_v = B_v(t),
	\]
	where we use the conditition $e_v \geq 0$ for all $(v, e) \in G$. Without this condition, there is no reason for $m(t)$ to be a feasible matching. In fact, one can easily construct instances where there exists such $\beta$ but no such feasible matchings.
\end{remark}

\subsection{An upper bound for $\E[\tau]$}

The proof of Lemma \ref{lemma: sufficiency} does not give a bound on $\E[\tau]$ as the definition of stability does not require an explicit bound, nor is the bound being given intrinsically as a byproduct of the proof technique, as opposed to the stability criteria in the framework of online assignment, where using Foster-Lyapunov theorem, the negative drift implies a bound on $\E[\tau]$ immediately.

However, this can be remedied by using a quantitative strengthening of Hsu–Robbins–Erd\H{o}s theorem.

\begin{proposition}[{\cite[Proposition 9.1]{Berkes2026}}]
	Let $f_1, f_2, \ldots$ be a sequence of independent copiees of a random variable $f \in L^1$ with $\E[f] = 0$ and $\sigma^2 = \E[f^2] < \infty$. For some constant $C_1, C_2 > 0$ which are universal, we have that for all $0 < \varepsilon \leq 1$, 
	\[
		1 + \sum_{N \in \N} \P\left(\left|\sum_{n = 1}^N f_n\right| > \varepsilon N\right) \leq C_1 \frac{\sigma^2}{\varepsilon^2} + C_2.
	\]
\end{proposition}

The proof of this proposition is effective, and carrying out the calculation in full, we find that it suffices to choose $C_1 = 8$ and $C_2 = 128(1 + 2e^4)\frac{\pi^2}{6}$, but the exact values are not important.

Using this result, we find that
\[
	1 + \sum_{n = N_i}^\infty \P\left(|T_i(n)| \geq \frac{n\delta_i}{2}\right) \leq C_1\cdot 4 \frac{\|\omega_i\|_2^2 \|\mu\|_2^2}{\delta_i^2} + C_2,
\]
implying
\[
	\sum_{n = 0}^\infty P(W_i(n) > 0) \leq N_i + C_1\cdot 4 \frac{\|\omega_i\|_2^2 \|\mu\|_2^2}{\delta_i^2} + C_2,
\]
and finally
\[
\begin{aligned}
	\E[\tau] 
	& \leq \sum_{i \in I} \sum_{n = 0}^\infty P(W_i(n) > 0) \\
	& = \sum_{i \in I} \left(\left\lceil \frac{2\max\{z_i, 0\}}{\delta_i} \right\rceil + C_1\cdot 4 \frac{\|\omega_i\|_2^2 \|\mu\|_2^2}{\delta_i^2} + C_2\right) = O\left(\sum_{i \in I} \frac{1}{\delta_i^2}\right).
\end{aligned}
\]

\begin{remark}
	In Lemma \ref{lemma: rounding}, we have assumed that $G$ has non-negative weights; this can be safely done in view of Theorem \ref{theorem: main result}, for such a matrix $N$ reduces the general-weight case to the non-negative-weight case.
	
	This reduction only incurs a bigger hidden constant, depending only on $N$, in the big-$O$ notation, but the order remains correct.
\end{remark}

On the one hand, we have an explicit dependence on the ``slack'' $\delta_i$. Moreover, this dependence is optimal and cannot be improved: there are cases where $\E[\tau] = \Omega\left(\sum_{i \in I} \frac{1}{\delta_i^2}\right)$. In a sense, the dependence on $\frac{1}{\delta_i}$ comes from the time it takes to get $W_i$ close to $0$, and the dependence on $\frac{1}{\delta_i^2}$ comes from the time it takes to get $W_i$ \emph{below} $0$. The stochasticity and the possibility of overshooting worsen the dependence, which is an intrinsic property of the model.

To illustrate this, consider a simplified example, where for some $i$, we have that $\Delta W_i(t)$ is a random variable where with probability $\delta_i^2$, we have $\Delta W_i(t) = -\frac{1}{\delta_i}$, and otherwise $\Delta W_i(t) = 0$. We have $\E[\Delta W_i(t)] = -\delta_i$ and $\E[\left(\Delta W_i(t)\right)^2] = 1$.

Now assume we start with $W_i(0) = \frac{1}{\delta_i}$. One step where $\Delta W_i(t) = -\frac{1}{\delta_i}$ is sufficient to have $W_i(t) = 0$, but to get to that step, we would need to wait $\frac{1}{\delta^2}$ steps in expectation.

On the other hand, this might seem to contradict our result on average-cost optimal policies \cite{Nguyen2026c} under the heavy-traffic regime where $\delta_i$ tends to $0$ for some fixed $i \in I$ and other $\delta_j$ are bounded away from $0$. In particular, using the queue length as the cost function, we showed that our policy achieves $\E[\tau] = \frac{C}{\delta_i} + O(1)$ for some effectively computable factor $C$ and absolutely bounded error term $O(1)$, and this is optimal with absolutely bounded error term. A similar phenomenon occurs in the hypergraph setting \cite{Mathieu2026}, where Mathieu showed that the correct order of optimal average queue length is $O\left(\sum_{i \in I} \frac{1}{\delta_i}\right)$.

The difference in both cases is that in our work on average-cost optimality and in Mathieu's work, it has been assumed that only one item arrives at a time,. In particular, the distribution $\mu$ has compact support, so the \emph{third} moment of $\Delta W_i(t)$ is uniformly bounded as $\delta_i$ tends to $0$. This is not the case in the above example, where we have $\E[|\Delta W_i(t)|^3] = \frac{1}{\delta_i}$.

In a sense, the uniform boundedness of third moment of $\mu$ prevents this phenomenon of large overshooting, which plays a central role in extending this line of work to average-cost optimality in stochastic matching on hypergraphs.
	\section{Conclusion}
\label{section: conclusion}

Taking a different path from the online assignment framework, we have revisited the stability criterion \texttt{NCOND} for stochastic matching on graphs, and generalised it to the case of hypergraphs (Theorem \ref{theorem: main result}). This answers the open problem of finding a suitable stability condition directly generalising \texttt{NCOND}, as well as the weighted variants.

Furthermore, this allows us to establish the linear algebraic criterion for stability in the general-weight case (Theorem \ref{theorem: main result}). Prior to this work, this has only been shown for graphs \cite{Comte2021}, unweighted hypergraphs \cite{Nguyen2026}, and eventually non-negative-weighted hypergraphs \cite{Mathieu2026, Nguyen2026a}.

Last but not least, this provides a suitable notion of bottleneck, paving the way to the studies of average-cost optimality in stochastic matchings on hypergraphs, which is the topic of a separated work \cite{Nguyen2026d}.
	
	\bibliographystyle{ieeetr}
	\bibliography{refs}
\end{document}